\documentclass[10pt, leqno]{article}
\usepackage[cp1251]{inputenc}
\usepackage[T2A,T1]{fontenc}
\usepackage[bulgarian,english]{babel}
\usepackage{multicol}
\usepackage{amsfonts,amsmath,amssymb}
\usepackage{authblk}
\usepackage{rotating}
\usepackage{mathtext}
\usepackage{textcomp}
\usepackage{lscape}
\usepackage{color, multirow}
\usepackage{graphicx}
\usepackage{float}
\newcommand{\be}{\begin{equation}}
\newcommand{\ee}{\end{equation}}

\newtheorem{theorem}{Theorem}

\newtheorem{definition}{Definition}

\newtheorem{remark}{Remark}

\title{\textsc{Poisson processes governed by inverse extremal processes with continuous time}}
\author[1]{Pavlina K. Jordanova}
\affil[1]{Faculty of Mathematics and Informatics, Konstantin
Preslavsky University of Shumen, 115 Universitetska Str., 9712
Shumen, Bulgaria.}
\author[2]{Kosto V. Mitov}
\affil[2]{Faculty of Pharmacy, Medical University-Pleven, 1 St. Kliment Ohridski Str.,  5800 Pleven, Bulgaria}
\date{}

\begin{document}
\maketitle

\begin{abstract} Homogeneous Poisson processes are widely used for modeling real-world
phenomena, however, they impose a too restrictive set of conditions, like equal
variances and homogeneity of the additive increments. This work introduces a new counting process obtained by
subordinating an ordinary Poisson process by an inverse continuous-time extremal process.
The univariate time intersections, the distribution of the additive increments, and the conditional and
bivariate joint probability laws are investigated.  It turns out that these processes have  independent,
 non-homogeneous additive increments, which makes this class more flexible for modeling real-world phenomena.


\end{abstract}
\selectlanguage{bulgarian}
\begin{center}
\textsc{Поасонови процеси управлявани от обратни екстремални процеси с непрекъснато време}

\smallskip
Павлина К. Йорданова, Косто В. Митов

\smallskip
Шуменски университет "Eп. Константин Преславски"$,$ Шумен, България

Медицински университет-Плевен, Плевен, България

\vspace{2cm}

\textbf{Резюме}
\end{center}
Хомогенни Поасонови процеси се използват широко при моделиране на реални процеси и явления от заобикалящия ни свят. От друга страна
хомогеннoстта по времето налага доста ограничителни условия като равни дисперсии и хомогенност на нарастванията на процеса.
В настояшата работа се въвеждa клас от броящи процеси, чрез индексиране на обикновен Поасонов процес с обратен екстремален процес с непрекъснато време.
За получения нов клас процеси са намерени основните характеристики: едномерни разпределения, разпределения на адитивните нараствания,
условните и двумерните съвместни разпределения на нарастванията, които са независими, но не са еднородни по времето. Това прави този клас процеси
по-гъвкав и разширява възможностите за приложения.

\selectlanguage{english}
\section{Preliminaries}\label{sec1}

Consider time points $0 \leq t_1 < t_2 < \ldots < t_n$, $n \in \mathbb{N}$, a right-continuous cumulative
 distribution function (c.d.f.) $F$, and probability density function (p.d.f.) $f$ with support $(a, b)$
 where $a = \inf\{x \in \mathbb{R}: F(x) > 0\}$, and $b = \sup\{x \in \mathbb{R}: F(x) < 1\} \leq \infty$.
In 1973 Resnick and Rubinovitch \cite{resnick1973structure} defined continuous-time $F$-extremal processes
 $\{Y(t): t \geq 0\}$ via their finite dimensional distributions
\begin{eqnarray*}
&&
F_{t_1, t_2, \ldots, t_n}(x_1, x_2, \ldots, x_n) \\
&=&
 F^{t_1}(\min(x_1, x_2, \ldots, x_n))F^{t_2 - t_1}(\min(x_2, x_3, \ldots, x_n)) \ldots F^{t_n - t_{n-1}}(x_n),\\
&& x_i \in \mathbb{R}, \,\, i = 1, 2, \ldots, n,
\end{eqnarray*}
and investigated their properties. Here, we are going to use the corresponding right-continuous
generalized inverse processes
\begin{eqnarray*}
&&
Z(t):= Y^\leftarrow(t) = \{z \in \mathbb{R}: Y(z) > t\}, \,\,t \in [a, b], \,\,Z(a) = Y^\leftarrow(a) =0.
\end{eqnarray*}
This entails that for  $s \in (a, b)$,
\begin{eqnarray}
 \label{InverseCDF}
 \mathbb{P}(Z(s) \leq t) &=& \mathbb{P}(Y(t) > s) = 1-F^t(s) = 1-\exp\{t\log(F(s))\} \\
\nonumber  &=& 1-\exp\{-tQ(s)\}, \quad t > 0,
\end{eqnarray}
where we  denote by $Q(s):=-\log(F(s))$. Equalities (\ref{InverseCDF}) are equivalent to the
fact that $Z(s) \in Exp(-\log(F(s)))$, which means that for any fixed $s\in (a, b)$ the random
 variable (r.v.) $Z(s)$ is exponentially distributed with parameter  $-\log(F(s))$. Then, the
 expectation $\mathbb{E}(Z(s)) = -\frac{1}{\log(F(s))}$, the variance $\mathrm{Var}(Z(s)) = \frac{1}{(\log(F(s)))^2}$,
 and the probability density function (p.d.f.) of $Z(s)$ is
\begin{eqnarray*}
&& P_{Z(s)}(t) = F^t(s)(-\log(F(s)) = Q(s)\exp\{-tQ(s)\}, \quad t > 0, \,\, s \in (a, b).
\end{eqnarray*}
For $t > 0$ and $s \in (a, b)$, its Laplace-Stieltjes transform always exists,
and $\displaystyle \mathbb{E}\left(e^{-tZ(s)}\right) = \frac{Q(s)}{t + Q(s)}$.

The additive increments of the inverse $F$-extremal processes are independent but
not homogeneous in time. For all $a < c < d < b$ these increments coincide in distribution
with $I_{A_{c,d}}Z(d)$, where $I_{A_{c,d}}$ is an indicator r.v. of the event $A_{c,d}$,
 with $\mathbb{P}({A_{c,d}}) = 1 - \frac{Q(d)}{Q(c)}$, i.e.,
\begin{eqnarray*}
&&\mathbb{P}(Z(d) - Z(c) \leq x)=  \left\{\begin{array}{ccc}
                                          \frac{Q(d)}{Q(c)} & , & x = 0 \\
                                        \frac{Q(d)}{Q(c)} +  \left(1-\frac{Q(d)}{Q(c)}\right)\left(1-\exp\{-xQ(d)\}\right)& , & x > 0.
                                        \end{array}
\right.
\end{eqnarray*}
The Laplace-Stieltjes transform of these additive increments is
\begin{eqnarray*}
&& \mathbb{E}\left(e^{-y(Z(d)-Z(c))}\right)=\frac{\mathbb{E}\left(e^{-yZ(d)}\right)}{\mathbb{E}\left(e^{-yZ(c)}\right)}\\
&=&\nonumber
 \frac{Q(d)(y + Q(c))}{Q(c)(y + Q(d))} = \frac{Q(d)}{Q(c)} +  \left(1-\frac{Q(d)}{Q(c)}\right)\frac{Q(d)}{y + Q(d)}.
\end{eqnarray*}
These processes are very well described in Resnick \cite{resnick1974inverses}.
The author shows that they are stochastically continuous if and only if the c.d.f. $F$ is continuous.

Throughout this paper we will denote by $\xi \in G_0(p)$ the fact that the r.v. $\xi$ is geometrically
distributed with probability mass function (p.m.f.) $\mathbb{P}(\xi = i) = (1-p)^ip$, $i = 0, 1, \ldots$.
For $\alpha > 0$, $\Gamma(\alpha)$ means the gamma function $\displaystyle \int_0^\infty x^{\alpha - 1}e^{-x}dx$. For $a > 0$
and $b > 0$, the well-known Beta function will be denoted by
 \begin{eqnarray*}
&& B(a,b) = \int_0^1 x^{a-1}(1-x)^{b-1}dx = \int_0^\infty \frac{x^{a-1}}{(1+x)^{a+b}}dx.
\end{eqnarray*}
In the next section we introduce a new class of random processes. These are homogeneous Poisson processes governed by an
inverse $F$-extremal process with continuous time. We will denote them by PPGI(F)EP. These are
the processes $\{N_1(t): t \geq 0\}$ defined in (\ref{1}). Furthermore, we investigate their univariate
time intersections, the distribution of the additive increments, and the conditional and bivariate
joint probability laws. The latter reveal the dependence structure of these processes. It turns out that
they have independent but not homogeneous additive  increments. In Section 3 these results are applied in
the particular case when \(F\) is the Fr\'{e}chet c.d.f. with tail parameter
$\alpha > 0$. We prove that in this case the c.d.f. of the $n$-th jump time $S_n$, $n = 1, 2, \ldots$, inherits
the tail behaviour of the Fr\'{e}chet distribution. Both have regularly varying right tail with
the same index $-\alpha$.

Throughout this work, $\stackrel{d}{=}$ denotes  equality in distribution, and the notation
$N \in HPP(\lambda)$ means that the random process $N$ is a homogeneous Poisson process with intensity $\lambda > 0$. The abbreviations
"p.g.f." and "m.g.f." are respectively  for probability and moment generating functions.

\section{Definition and main results}\label{sec2}

\begin{definition} \label{def1} Consider $N_0 \in HPP(1)$, and let $Z(t)$ be an inverse $F$-extremal process with
$a = inf\{x: F(x)>0\} = 0$ which is independent of $N_0$. We call the process
\begin{eqnarray}\label{1}
&& N_1:=\{N_1(t), \quad t \geq 0\} = \{N_0(Z(t)), \quad t \geq 0\},
\end{eqnarray}
a Poisson process governed by an inverse \(F\)-extremal process with continuous time.

Briefly, we will denote this by $N_1 \in PPGI(F)EP$.
\end{definition}

Obviously, these processes are Cox processes. Further on we investigate their properties.
The next results describe their time intersections and additive increments. They show
that these increments are over-dispersed, and they are not homogeneous in time.

\begin{theorem}\label{Th:1}
If $N_1 \in PPGI(F)EP$, then
\begin{itemize}
  \item [i)] for all $t \in (0, b)$, $N_1(t) \in G_0\left(\frac{Q(t)}{1+Q(t)}\right)$, where $Q(t):=-\log(F(t))$,
  \begin{eqnarray*}
&&   \mathbb{P}(N_1(t) = k) = \left(\frac{1}{1+Q(t)}\right)^k\frac{Q(t)}{1+Q(t)}, \quad k = 0, 1, \ldots, \\
&&\mathbb{P}(N_1(t) \leq x) = 1 - \left(\frac{1}{1+Q(t)}\right)^{[x]+1}, \quad x > 0, \nonumber \\
 &&\mathbb{E}(N_1(t)) = \frac{1}{Q(t)}, \quad \mathrm{Var}(N_1(t)) = \frac{1}{(Q(t))^2} +  \frac{1}{Q(t)}, \nonumber \\
&& \mathbb{E}\left(z^{N_1(t)}\right) = \frac{Q(t)}{1 + Q(t) - z}, \,\, |z| \leq 1. \nonumber
\end{eqnarray*}
 \item [ii)] For all $0 \leq t_1 < t_2  < b$, the increment $N_1(t_2) - N_1(t_1) \stackrel{d}{=}I_{B_{t_1,t_2}}\eta(t_2)$,
where $I_{B_{t_1,t_2}}$ is an indicator r.v. of the event $B_{t_1,t_2}$, with
$\mathbb{P}(B_{t_1,t_2}) = 1 - \frac{Q(t_2)}{Q(t_1)}$, $\eta(t_2) \in G_0\left(\frac{Q(t_2)}{1 + Q(t_2)}\right)$,
and $I_{B_{t_1,t_2}}$ and $\eta(t_2)$ are independent, i.e.,
\begin{eqnarray*}
&& \mathbb{P}(N_1(t_2) - N_1(t_1) = k)\\
&=& \nonumber  \left\{\begin{array}{lll}
                                          \displaystyle \frac{Q(t_2)(1+Q(t_1))}{Q(t_1)(1+Q(t_2))},   \ \ \ \ \ \ k = 0 \\
                                        \displaystyle \left(1-\frac{Q(t_2)}{Q(t_1)}\right) \frac{Q(t_2)}{1+Q(t_2)}\left(\frac{1}{1+Q(t_2)}\right)^k,  \ \ \ k \in \mathbb{N}                                        \end{array}
\right.\\
&& \mathbb{E}(N_1(t_2)-N_1(t_1)) = \frac{Q(t_1)-Q(t_2)}{Q(t_1)Q(t_2)} = \frac{1}{Q(t_1)}-\frac{1}{Q(t_2)}.\nonumber
\end{eqnarray*}
The additive increments of $N_1$ are overdispersed, and more precisely
\begin{eqnarray*}
\mathrm{Var}(N_1(t_2)-N_1(t_1)) = \left(\frac{1}{Q(t_2)}-\frac{1}{Q(t_1)}\right)\left(1+\frac{1}{Q(t_1)}+\frac{1}{Q(t_2)}\right).
\end{eqnarray*}

The probability generating function (p.g.f.) of these additive increments is
\begin{eqnarray*}
&& \mathbb{E}\left(z^{N_1(t_2)-N_1(t_1)}\right) =  \frac{Q(t_2)}{Q(t_1)} +  \left(1-\frac{Q(t_2)}{Q(t_1)}\right)\frac{Q(t_2)}{1 + Q(t_2) - z}, \quad |z| \leq 1.\\
&&\mathbb{E}\left(z^{N_1(t_2)-N_1(t_1)}\right) = \frac{Q(t_2)(1-z+Q(t_1))}{Q(t_1)(1-z+Q(t_2))}
= \frac{\mathbb{E}\left(z^{N_1(t_2)}\right) }{\mathbb{E}\left(z^{N_1(t_1)}\right)}.\nonumber
\end{eqnarray*}
 The latter means that the additive increments of $N_1$ are independent.
\end{itemize}
\end{theorem}
\begin{remark} The results in Theorem  \ref{Th:1}
allow us to conclude that Poisson processes subordinated by inverse $F$-extremal processes,
 i.e., $\{N_1(t): t \geq 0\}$, have independent additive increments, and are not homogeneous in time.
\end{remark}
The bivariate and conditional distributions are described in the next theorem.

\begin{theorem}\label{Th:2}
If $N_1 \in PPGI(F)EP$, then,
\begin{itemize}
 \item [i)] for all $0 \leq t_1 < t_2 \leq b$ the p.g.f.s of their bivariate time-intersections are:
 $$\mathbb{E}(z_1^{N_1(t_1)}z_2^{N_1(t_2)}) = \frac{Q(t_2)(1-z_2+Q(t_1))}{(1-z_1z_2+Q(t_1))(1-z_2+Q(t_2))},\quad |z_1| \leq 1, \,\, |z_2| \leq 1.$$
  \item [ii)] for all $0 \leq t_1 < t_2 \leq b$, $n_1 = 0, 1, \ldots$, and $n_2 = 0, 1, \ldots$:
   $$\mathbb{P}(N_1(t_1) = n_1, N_1(t_2) = n_2)=\left\{\begin{array}{ccc}
             \frac{Q(t_2)}{(1+Q(t_1))^{n_1}(1+Q(t_2))} & , & n_1 = n_2 \\
             \frac{Q(t_2)(Q(t_1)-Q(t_2))}{(1+Q(t_1))^{n_1+1}(1+Q(t_2))^{n_2-n_1+1}}& , &  n_1 < n_2
              \end{array}
              \right.$$
  \item [iii)]  For all $0 \leq t_1 < t_2 \leq b$ and $n_1 = 0, 1, \ldots$, the r.v. $$(N_1(t_2)|N_1(t_1) = n_1)
   \stackrel{d}{=} N_1(t_2) - N_1(t_1) + n_1 \stackrel{d}{=} I_{B_{t_1,t_2}}\eta(t_2) + n_1,$$ where $I_{B_{t_1,t_2}}$ is an indicator r.v.
   of the event $B_{t_1,t_2}$, with $\mathbb{P}(B_{t_1,t_2}) = 1 - \frac{Q(t_2)}{Q(t_1)}$, $\eta(t_2) \in G_0\left(\frac{Q(t_2)}{1 + Q(t_2)}\right)$
    and $I_{B_{t_1,t_2}}$ and $\eta(t_2)$ are independent i.e. for all $n_2 = n_1, n_1+1, \ldots$
 \begin{eqnarray*}
&&\mathbb{P}(N_1(t_2) = n_2| N_1(t_1) = n_1)\\
& =&  \left\{\begin{array}{ccc}
                                          \frac{Q(t_2)(1+Q(t_1))}{Q(t_1)(1+Q(t_2))} & , & n_1 = n_2 \\
                                        \left(1-\frac{Q(t_2)}{Q(t_1)}\right) \frac{Q(t_2)}{1+Q(t_2)}\left(\frac{1}{1+Q(t_2)}\right)^{n_2-n_1}& , & n_1 < n_2                                        \end{array}
\right.\\
 && \mathbb{E}(N_1(t_2)| N_1(t_1) = n_1) = \frac{Q(t_1)-Q(t_2)}{Q(t_1)Q(t_2)}+n_1 = \frac{1}{Q(t_1)}-\frac{1}{Q(t_2)} +n_1,\\
&& \mathrm{Var}(N_1(t_2)| N_1(t_1) = n_1) = \left(\frac{1}{Q(t_2)}-\frac{1}{Q(t_1)}\right)\left(1+\frac{1}{Q(t_1)}+\frac{1}{Q(t_2)}\right).\\
&&   \mathrm{cov}(N_1(t_1),N_1(t_2))=\mathrm{Var}(N_1(t_1)),\\
&& \mathrm{corr}(N_1(t_1),N_1(t_2))=\sqrt{\frac{\mathrm{Var}(N_1(t_1))}{\mathrm{Var}(N_1(t_2))}} = \frac{Q(t_2)}{Q(t_1)}\sqrt{\frac{1+Q(t_1)}{1+Q(t_2)}}.\\
&& \mathbb{E}\left(z^{N_1(t_2)}|N_1(t_1)=n_1\right) =  z^{n_1}\left\{\frac{Q(t_2)}{Q(t_1)} +  \left(1-\frac{Q(t_2)}{Q(t_1)}\right)\frac{Q(t_2)}{1 + Q(t_2) - z}\right\},  |z| \leq 1.
\end{eqnarray*}
 \item [iv)] For all $0 \leq t_1 < t_2 \leq b$,  $n_1 = 0, 1, \ldots$,  $n_2 = n_1, n_1 + 1, \ldots$,  and $p:=\frac{1+Q(t_2)}{1+Q(t_1)}$

 $$(N_1(t_1)| N_1(t_2) = n_2) \stackrel{d}{=} min(\xi, n_2),$$ where $\xi \in G_0(1-p)$. That is,
    \begin{equation*}
\mathbb{P}(N_1(t_1) = n_1| N_1(t_2) = n_2) =  \left\{\begin{array}{ccc}
 p^{n_1}\left(1 -p\right)& , & n_1 < n_2  \\
                                         p^{n_1} & , & n_1 = n_2
                                                                             \end{array}
\right.
\end{equation*}
 $$\mathbb{E}\left(z_1^{N_1(t_1)}| N_1(t_2) = n_2\right) = \frac{1-p+p(zp)^{n_2}(1-z)}{1-zp},$$
$$\mathbb{E}(N_1(t_1)| N_1(t_2) = n_2) = \frac{p(1-p^{n_2})}{1-p},$$
$$\mathrm{Var}(N_1(t_1)| N_1(t_2) = n_2) = \frac{(2n_2-1)p^{n_2+2}-(2n_2+1)p^{n_2+1}+p^2+p}{(1-p)^2}.$$
\end{itemize}
\end{theorem}

Next in this section, analogously to renewal processes, we will find the distribution of the
$n$-th jump time $S_n$, $n = 1, 2, \ldots$ of $\{N_1(t):t \in [0, b)\}$.

\begin{theorem} \label{Th:3} If $N_1 \in PPGI(F)EP$ with $n$-th jump time $S_n$, $n = 1, 2, \ldots$, then,
\begin{itemize}
  \item [i)] The c.d.f. of $S_n$  is
\begin{eqnarray*}
&& \mathbb{P}(S_n \leq t) = \left(\frac{1}{1+Q(t)}\right)^n, \quad t \geq 0.
\end{eqnarray*}
   \item [ii)] The p.d.f. of $S_n$  is
\begin{eqnarray*}
 && P_{S_n}(t) = nQ'(t)\left(\frac{1}{1+Q(t)}\right)^{n+1}, \quad t \geq 0, \,{\text{ where }} Q'(t) = \frac{-f(t)}{F(t)}.
\end{eqnarray*}
\end{itemize}
\end{theorem}

\section{Fr$\acute{e}$chet case} The Fr$\acute{e}$chet extremal process appears as a limiting process in the Invariance principle of maxima (Theorem 4.20 in \cite{resnick1987extreme}). Its composition with a stable subordinator is considered in \cite{Jordanova2004}. Let us now assume that the conditions of Theorem \ref{Th:1}
are fulfilled, and additionally, for some $\alpha > 0$, $F(x) = \exp\{-x^{-\alpha}\}$, $x \geq 0$.
Then, $\{Z(t): t\geq 0\}$ is an inverse Fr$\acute{e}$chet-extremal process,  $Q(t) = t^{-\alpha}$, $t > 0$, and
 for all $t > 0$, and $s > 0$, $\mathbb{P}(Z(s) \leq t) = 1 - \exp\{-ts^{-\alpha}\}$, i.e.
$Z(s) \in Exp(s^{-\alpha})$, therefore, $\mathbb{E}Z(s) = s^\alpha$, and  $\mathrm{Var}Z(s) = s^{2\alpha}$.
Its additive increments are independent but not homogeneous in time. For all $0 < c < d $ these
increments coincide in distribution with $I_{A_{c,d}}Z(d)$, where $I_{A_{c,d}}$ is an indicator r.v.
of the event ${A_{c,d}}$, independent of $Z(d)$, with $\mathbb{P}({A_{c,d}}) = 1 - \left(\frac{c}{d}\right)^\alpha$, i.e.
\begin{eqnarray*}\label{IncrementsZFr}
&& \mathbb{P}(Z(d) - Z(c) \leq x)=  \left\{\begin{array}{ccc}
                                          \left(\frac{c}{d}\right)^\alpha & , & x = 0 \\
                                        \left(\frac{c}{d}\right)^\alpha +  \left(1-\left(\frac{c}{d}\right)^\alpha\right)\left(1-e^{-xd^{-\alpha}}\right)& , & x > 0.
                                        \end{array}
\right.
\end{eqnarray*}
The Laplace-Stieltjes transform of these additive increments is
\begin{eqnarray*}\label{mgfZFr}
&& \mathbb{E}\left(e^{-y(Z(d)-Z(c))}\right) = \frac{yc^\alpha+1}{yd^\alpha+1},
\end{eqnarray*}
 Next we have $N_1(t) \in G_0\left(\frac{1}{1+t^\alpha}\right)$, i.e.,
  \begin{eqnarray*}\label{PMFofN1Fr}
  && \mathbb{P}(N_1(t) = k) = \left(\frac{t^\alpha}{1+t^\alpha}\right)^k\frac{1}{1+t^\alpha}, \quad k = 0, 1, \ldots,\\
  && \mathbb{P}(N_1(t) \leq x) = 1 - \left(\frac{t^\alpha}{1+t^\alpha}\right)^{[x]+1}, \quad x > 0,\nonumber\\
&& \mathbb{E}(N_1(t)) = t^\alpha, \quad \mathrm{Var}(N_1(t)) = t^{2\alpha} +  t^\alpha,\nonumber \\
&&  \mathbb{E}\left(z^{N_1(t)}\right) = \frac{1}{1 + t^\alpha(1 - z)}, \,\, |z| \leq 1.\nonumber
\end{eqnarray*}

For all $0 \leq t_1 < t_2$, the additive increment $N_1(t_2) - N_1(t_1) \stackrel{d}{=} I_{B_{t_1, t_2}}\eta(t_2)$,
where $I_{B_{t_1, t_2}}$ is the indicator r.v. of an event ${B_{t_1, t_2}}$,
with $\mathbb{P}({B_{t_1, t_2}}) = 1 - \left(\frac{t_1}{t_2}\right)^\alpha$,
$\eta(t_2) \in G_0\left(\frac{1}{1 + t_2^\alpha}\right)$, and $I_{B_{t_1, t_2}}$ and $\eta(t_2)$ are independent,
\begin{eqnarray*}\label{IncrementsN1Fr}
&& \mathbb{P}(N_1(t_2) - N_1(t_1) = k) =  \left\{\begin{array}{ccc}
                                          \frac{t_1^\alpha+1}{t_2^\alpha+1} & , & k = 0 \\
                                        \left(1 - \left(\frac{t_1}{t_2}\right)^\alpha\right) \frac{1}{1+t_2^\alpha}\left(\frac{t_2^\alpha}{1+t_2^\alpha}\right)^k& , & k \in \mathbb{N}                                        \end{array}
\right.\\
&&\mathbb{E}(N_1(t_2)-N_1(t_1)) = t_2^\alpha - t_1^\alpha, \quad \mathrm{Var}(N_1(t_2)-N_1(t_1)) = (t_2^\alpha-t_1^\alpha)(1+t_1^\alpha+t_2^\alpha).\nonumber
\end{eqnarray*}
The p.g.fs. of these additive increments are
\begin{eqnarray*}\label{PGFNIncrementsFr}
&& \mathbb{E}\left(z^{N_1(t_2)-N_1(t_1)}\right) =  \frac{t_1^\alpha(1-z)+1}{t_2^\alpha(1-z)+1}, \quad |z| \leq 1.
\end{eqnarray*}
The p.g.f.s of their bivariate time-intersections are:
\begin{eqnarray*}
&& \mathbb{E}(z_1^{N_1(t_1)}z_2^{N_1(t_2)}) = \frac{t_1^\alpha(1-z_2)+1}{t_1^\alpha(t_1^\alpha(1-z_1z_2)+1)(t_2^\alpha(1-z_2)+1)},\quad |z_1| \leq 1, \,\, |z_2| \leq 1.
\end{eqnarray*}
For all $n_1 = 0, 1, \ldots$, and $n_2 = 0, 1, \ldots$:
\begin{eqnarray*}
&&\mathbb{P}(N_1(t_1) = n_1, N_1(t_2) = n_2)=\left\{\begin{array}{ccc}
             \frac{t_1^{\alpha n_1}}{(1+t_1^\alpha)^{n_1}(1+t_2^\alpha)} & , & n_1 = n_2 \\
             \frac{t_2^\alpha - t_1^\alpha}{t_2^{\alpha n_1}(1+t_1^\alpha)^{n_1+1}t_2^{n_2-n_1+1}(1+t_2^\alpha)}& , &  n_1 < n_2
              \end{array}
              \right..
\end{eqnarray*}

For any $n_1 = 0, 1, \ldots$,  the r.v. $(N_1(t_2)|N_1(t_1) = n_1) \stackrel{d}{=} N_1(t_2) - N_1(t_1) + n_1$,
\begin{eqnarray*}
&& \mathrm{cov}(N_1(t_1),N_1(t_2))=\mathrm{Var}(N_1(t_1)) = t_1^{2\alpha} +  t_1^\alpha,\\
&&\mathrm{corr}(N_1(t_1),N_1(t_2))=\sqrt{\frac{t_1^{2\alpha} +  t_1^\alpha}{t_2^{2\alpha} +  t_2^\alpha}}.
\end{eqnarray*}

For all  $n_1 = 0, 1, \ldots$,  $n_2 = n_1, n_1 + 1, \ldots$,  and $p:=\frac{t_1^\alpha(1+t_2^\alpha)}{t_2^\alpha(1+t_1^\alpha)}$,
\begin{eqnarray*}
&& (N_1(t_1)| N_1(t_2) = n_2) \stackrel{d}{=} \min(\xi, n_2),
\end{eqnarray*}
 where $\xi \in G_0(1-p)$. This distribution is described in Theorem \ref{Th:2}.

The c.d.f. of the $n$-th jump time $S_n$, $n = 1, 2, \ldots$  is
\begin{eqnarray}\label{cdfSn}
&& \mathbb{P}(S_n \leq t) = \left(\frac{t^\alpha}{1+t^\alpha}\right)^n, \quad t \geq 0,
\end{eqnarray}
 and the corresponding p.d.f. is
\begin{eqnarray*}
&& P_{S_n}(t) = n\alpha t^{-\alpha-1}\left(\frac{t^\alpha}{1+t^\alpha}\right)^{n+1} = n\alpha \frac{t^{n\alpha-1}}{(1+t^\alpha)^{n+1}} , \quad t \geq 0.
\end{eqnarray*}
This distribution is called the transformed beta distribution, and is described, for example, in \cite{venter1983transformed}.
The tail of its c.d.f. is regularly varying with parameter $-\alpha < 0$. Its hazard function is
$ \displaystyle h(t) = \frac{n\alpha}{t(1+t^\alpha)((t^{-\alpha}+1)^n-1)},$ $t > 0$.
Its center is described via the mode, which is equal to $\displaystyle \sqrt[\alpha]{\frac{n\alpha-1}{\alpha+1}}$, when $\alpha \geq \frac{1}{n}$,
and to $0$, if $\alpha \in \left(0, \frac{1}{n}\right)$.
In the case where $\alpha > 1$, the mean exists and is $\displaystyle \mathbb{E}(S_n) = nB\left(n+\frac{1}{\alpha}, 1-\frac{1}{\alpha}\right)$.
For $\alpha > 2$, the variance exists and
 $\displaystyle \mathrm{Var}(S_n) = nB\left(n+\frac{2}{\alpha}, 1-\frac{2}{\alpha}\right)-\left(nB\left(n+\frac{1}{\alpha}, 1-\frac{1}{\alpha}\right)\right)^2.$
For $n = 1$, the transformed beta distribution of $S_1$ is log-logistic with tail parameter $\alpha > 0$.
Therefore, formula (\ref{cdfSn}) implies that $S_n$ coincides in distribution with the maximum of $n$ independent and
 identically log-logistically distributed r.v.s with tail parameter $\alpha > 0$.

\section*{Acknowledgements}
The first author was partially supported by the Project "Statistical methods for modelling extremal events and anomaly detection", KP-06-Austria/1, 11.07.2025, Bulgarian National Science Fund, Bulgaria. The second author gratefully acknowledges
the support provided by project  KP-06-H02-00005 of NSF  at the Bulgarian
Ministry of Education and Science.

\begin{minipage}[0.5]{6cm}
Pavlina Jordanova, Prof., PhD

\texttt{e-mail:pavlina\_kj@abv.bg}

115 Universitetska str.,

9700 Shumen, Bulgaria.
\end{minipage}
\begin{minipage}[0.5]{6cm}
\selectlanguage{bulgarian}
Павлина Йорданова, Проф., д-р

\selectlanguage{english}
\texttt{e-mail:p.jordanova@shu.bg}

\selectlanguage{bulgarian}
ул. 'Университетска', 115,

9700 Шумен, България.
\end{minipage}

\selectlanguage{english}
\vspace{1cm}
\begin{minipage}[0.5]{6cm}
Kosto Mitov, Prof., DrSci

\texttt{e-mail:kmitov@yahoo.com}

1 St. Kliment Ohridski str.,

5800 Pleven, Bulgaria.
\end{minipage}
\begin{minipage}[0.5]{6cm}
\selectlanguage{bulgarian}
Косто Митов,  Проф., дмн

\selectlanguage{english}
\texttt{e-mail:kosto.mitov@mu-pleven.bg}

\selectlanguage{bulgarian}
ул. 'Св. Климент Охридски', 1,

5800 Плевен, България.
\end{minipage}


\begin{thebibliography}{99}
\bibitem{Jordanova2004} P. K. Jordanova, An Extremal Transfer Theorem. Mathematics and Education in Mathematics, vol. 33, (2004), pp. 225-231.
\bibitem{resnick1973structure} S. I. Resnick, M. Rubinovitch, The structure of extremal processes. Advances in Applied Probability, vol. 5.2, (1973), pp. 287-307.
\bibitem{resnick1974inverses} S. I. Resnick, Inverses of extremal processes. Advances in Applied Probability, vol. 6(2), (1974), pp. 392-406.
\bibitem{resnick1987extreme} S. I. Resnick. Extreme values, regular variation and point processes, vol. 4, New York, Springer-Verlag, 1987.
\bibitem{venter1983transformed} G. Venter, Transformed beta and gamma distributions and aggregate losses, Proceedings of the Casualty
 Actuarial Society, vol. 70 (133), (1983), pp. 156-166.
\end{thebibliography}
\end{document}